\documentclass[12pt,a4paper,reqno]{amsart}
\usepackage[utf8]{inputenc}
\usepackage[margin=3cm]{geometry}
\usepackage{amsmath,amssymb,amsthm,mathtools}
\usepackage{graphicx,microtype,flafter,placeins,needspace}
\usepackage[hidelinks]{hyperref}
\hypersetup{
  pdftitle={A single transition between types of isoperimetric sets in the plane with ball density},
  pdfauthor={Rosa Pavlak and Xi Sisi Shen},
  pdfsubject={The unique transition between the type B and type C candidate profiles}
}
\graphicspath{{figures/}}
\numberwithin{equation}{section}
\newtheorem{theorem}{Theorem}
\newtheorem{proposition}{Proposition}
\newtheorem{lemma}{Lemma}
\newtheorem{corollary}{Corollary}

\newcommand{\D}{D}
\newcommand{\Bfam}{\mathcal B}
\newcommand{\Cfam}{\mathcal C}
\newcommand{\PB}{P_B}
\newcommand{\PC}{P_C}
\newcommand{\AB}{A_B}
\newcommand{\AC}{A_C}
\newcommand{\IB}{I_B}
\newcommand{\IC}{I_C}
\newcommand{\vol}{V_\lambda}
\newcommand{\per}{P_\lambda}
\newcommand{\dd}{\,d}

\DeclareMathOperator{\sgn}{sgn}
\allowdisplaybreaks[2]
\title[A single transition for the planar ball density]{A single transition between types of isoperimetric sets in the plane with ball density}
\author{Rosa Pavlak}
\address{Department of Mathematics, CUNY City Tech, New York, NY 11201, USA}
\email[R.\ Pavlak]{rosa.pavlak@mail.citytech.cuny.edu}
\author{Xi Sisi Shen$^*$}
\address{Department of Mathematics, CUNY City Tech, New York, NY 11201, USA}
\email[X.\ S.\ Shen]{xi.shen15@citytech.cuny.edu}
\thanks{$^*$Supported in part by NSF grant DMS-2601275.}
\date{}

\begin{document}
\begin{abstract}
In this note, we consider the planar ball density which is equal to a constant
$\lambda\in(0,1)$ on the unit ball and equal to $1$ outside.
We resolve a question by Ca\~nete, Miranda Jr., and Vittone by confirming
a single transition between the two competing families of isoperimetric
sets for large area. We also prove that the intersection is transverse
and that the transition area depends smoothly on $\lambda$.
\end{abstract}
\maketitle

\section{Introduction}

For $\lambda \in (0,1)$, consider the ball density $f_\lambda: \mathbb{R}^2\rightarrow\mathbb{R}$ given by
\begin{equation}\label{eq:density}
 f_\lambda(x)=
 \begin{cases}
  \lambda,& |x|\leq 1,\\
  1,& |x|>1.
 \end{cases}
\end{equation}
The weighted area and weighted perimeter of a closed set $E$ with finite smooth perimeter are defined, respectively, by
\begin{equation}\label{eq:functionals}
 \vol(E)=\int_E f_\lambda(x)\dd x,
 \qquad
 \per(E)=\int_{\partial E}f_\lambda(s)ds.
\end{equation} In particular, an arc lying
on the unit circle has weight $\lambda$. We write
\[
 \mathcal I(v)
 =\inf_E\{\per(E):\vol(E)=v,\ E\text{ has finite smooth perimeter}\}
\]
for the perimeter of the isoperimetric set of area $v$. In \cite{CMV}, Ca\~nete, Miranda Jr., and Vittone  prove existence of isoperimetric sets for the ball density and reduce their classification down to three types. The three types are:
\begin{enumerate}
    \item[(A)] balls entirely contained in the unit ball
    \item[(B)] regions containing the unit ball and bounded by an arc of the unit circle and an exterior circular arc meeting at angle $\arccos\lambda$
    \item[(C)] balls meeting the unit circle
orthogonally.
\end{enumerate} 

\begin{figure}[htbp]
 \centering
 \includegraphics[width=0.83\linewidth]{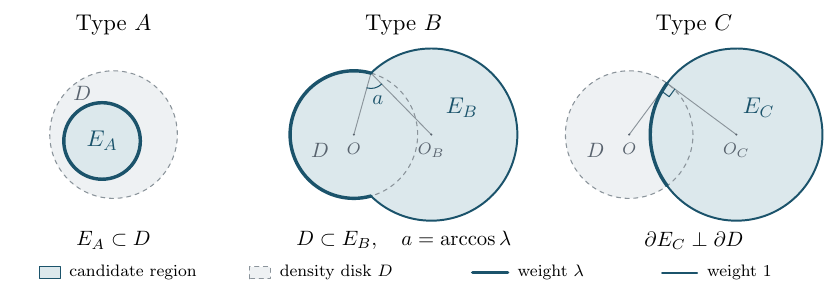}
 \caption{The three isoperimetric candidates for the ball density.}
 \label{fig:type_ABC_sets}
\end{figure}

\newpage
For an area larger than $\lambda\pi$,
only type-$B$ and type-$C$ are isoperimetric. The remark following
\cite[Theorem 3.23]{CMV}, and Question 2 in its final list of open
questions, ask whether the transition between them occurs at a single area.

In this paper, we prove a comparison theorem for the type-$B$ and
type-$C$ families. Let $\Bfam$ and $\Cfam$ denote these families, including
the unit ball as the degenerate type-$B$ endpoint. A description of these geometric
representatives are given in Section~\ref{sec:candidates}. Let us define
\begin{equation}\label{eq:profiles-def}
 \begin{split}
  \IB(v)&=\inf\{\per(E):E\in\Bfam,\ \vol(E)=v\},\\
  \IC(v)&=\inf\{\per(E):E\in\Cfam,\ \vol(E)=v\}.
 \end{split}
\end{equation}
Our main result is the following:

\begin{theorem}\label{thm:transition}
For every $\lambda\in(0,1)$, there exists a unique number
$v_*(\lambda)>\lambda\pi$ such that
\[
 \IB(v_*)=\IC(v_*).
\]
Moreover,
\begin{equation}\label{eq:transition-signs}
 \begin{cases}
  \IB(v)<\IC(v),&\lambda\pi<v<v_*,\\
  \IB(v)>\IC(v),&v>v_*.
 \end{cases}
\end{equation}
The intersection is transverse:
\[
 \left.\dfrac{d}{dv}\bigl(\IB(v)-\IC(v)\bigr)\right|_{v=v_*}>0.
\]
The functions $v_*(\lambda)$ and
$p_*(\lambda):=\IB(v_*(\lambda))$ are smooth for $\lambda\in(0,1)$.
\end{theorem}

We have the following persistence result:

\begin{corollary}\label{cor:persistence}
Let $\lambda\in(0,1)$ and $\lambda\pi<v_0<v$. If
$\IC(v_0)\leq\IB(v_0)$, then $\IC(v)<\IB(v)$.
\end{corollary}

Combining Theorem~\ref{thm:transition} with the geometric results of
\cite{CMV} gives the following classification:

\begin{corollary}\label{cor:geometry}
For the density \eqref{eq:density}, the isoperimetric sets are as follows,
up to sets of measure zero:
\begin{enumerate}
 \item If $0<v<\lambda\pi$, they are balls of radius
 $\sqrt{v/(\lambda\pi)}$ contained in the unit ball.
 \item If $v=\lambda\pi$, the isoperimetric set is the unit ball.
 \item If $\lambda\pi<v<v_*(\lambda)$, they are the type-$B$ regions of area $v$.
 \item If $v=v_*(\lambda)$, the isoperimetric sets are precisely the
 type-$B$ and type-$C$ regions of that area.
 \item If $v>v_*(\lambda)$, they are the type-$C$ regions of area $v$.
\end{enumerate}
Within each of the type-$B$ and type-$C$ families, the region of prescribed
area is unique up to rotations about the origin. Thus, the two transition
thresholds in \cite[Theorem 3.23]{CMV} can be taken to be equal.
\end{corollary}

Corollary~\ref{cor:geometry} relies on the existence of a minimizer and
exhaustiveness of the three candidate families established in
\cite[Theorem 3.18 and Proposition 3.22]{CMV}. The analytic comparison in
Theorem~\ref{thm:transition} is proven directly and does not rely on these results.

We now describe the main idea of the proof. If $\PB(R),\AB(R)$ and
$\PC(R),\AC(R)$ denote perimeter and area in the two families at radius
$R$, we show that
\begin{equation}\label{eq:strategy-variation}
 \AB'(R)=R\PB'(R),\qquad \AC'(R)=R\PC'(R).
\end{equation}
For all $R>0$, we prove the uniform comparison
\begin{equation}\label{eq:strategy-radius}
 \PB(R)-\PC(R)>2\lambda(a-s)>0,
 \qquad a=\arccos\lambda,\quad s=\sin a.
\end{equation}
For a common perimeter $p>2\lambda\pi$, let $r_B(p)$ and $r_C(p)$ be
the corresponding radii. Estimate \eqref{eq:strategy-radius} implies
$r_B(p)<r_C(p)$. Consequently, the area difference
\[
 G(p)=\AB(r_B(p))-\AC(r_C(p))
\]
satisfies
\[
 G'(p)=r_B(p)-r_C(p)<0.
\]
We show that $G$ is positive at the lower endpoint. The uniform gap in
\eqref{eq:strategy-radius}, together with $\PC'<2\pi$, bounds $G'$
above by a negative constant and hence gives $G(p)\to-\infty$ as
$p\to\infty$. Its unique zero gives the desired transition.

The paper is organized as follows. In Section~\ref{sec:candidates}, we
describe the candidate families and establish the explicit parametrizations
and inverse maps needed for the main proof. The comparison at a fixed
radius is proved in Section~\ref{sec:radius}. Section~\ref{sec:perimeter}
establishes the common-perimeter comparison. In Section~\ref{sec:existence},
we prove Theorem~\ref{thm:transition}, including transversality and smooth
dependence on $\lambda$, and deduce Corollary~\ref{cor:persistence}.
Section~\ref{sec:consequences} proves the geometric classification in
Corollary~\ref{cor:geometry}.

\section*{Declaration of AI Use}
We used an agentic AI program, Agentic Lean Math Assistant, along with
GPT-6-Astra as the coordinating model and GPT-5.6-Sol, GPT-5.6-Terra,
and GPT-5.6-Luna as subagents. The program came up with the proofs for the
lemmas, propositions and main theorem, and formalized the arguments in
Lean. The formalization passed Lean's kernel checks, and a separate
AI-assisted semantic audit found the formal statements consistent with
their mathematical exposition. The program was the same one that was
used for \cite{LPPS}. The authors carefully verified the proofs in this paper and wrote the final manuscript in their own words. The figures were
produced using ChatGPT Astra Pro.

\section{The candidate families}\label{sec:candidates}

Fix $\lambda\in(0,1)$ and let
\begin{equation}\label{eq:notation}
 a=\arccos\lambda,\qquad s=\sqrt{1-\lambda^2},\qquad
 S(t)=t-\sin t\cos t.
\end{equation}
We have that $0<a<\pi/2$, $\cos a=\lambda$, and $\sin a=s$.
The area of a circular segment of radius $\rho$ and central angle $2t$ is
$\rho^2S(t)$ for $0\leq t\leq\pi$.

\begin{figure}[htbp]
 \centering
 \includegraphics[width=0.8\linewidth]{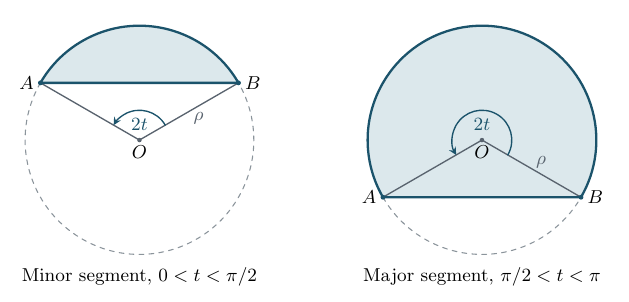}
 \caption{The two types of circular segments are the minor and the major.
 The formula for the area is consistent between the two, and is given by
 $\rho^2S(t)$.}
 \label{fig:circular-segments}
\end{figure}

A direct calculation shows that
\begin{equation}\label{eq:S-identities}
 S'(t)=2\sin^2t,\qquad
 S(\pi-t)=\pi-S(t),\qquad
 S(0)=0.
\end{equation}
In particular, $S$ is strictly increasing on $[0,\pi]$.

\subsection{Geometric representatives}

Let $\D=B(0,1)$ and $e_1=(1,0)$. For $R>0$, set
\begin{equation}\label{eq:sets}
 \begin{split}
  d_B(R)&=\sqrt{R^2+1-2\lambda R},\\
  E_B(R)&=\D\cup B(d_B(R)e_1,R),\\
  E_C(R)&=B(\sqrt{1+R^2}\,e_1,R).
 \end{split}
\end{equation}
We also set $E_B(0)=\D$. The family $\Bfam$ consists of all rotations of
the sets $E_B(R)$, $R\geq0$, and $\Cfam$ consists of all rotations of
$E_C(R)$, $R>0$.

For type $B$, the two circles intersect in two points because
\[
 (R-1)^2<d_B(R)^2<(R+1)^2.
\]
The angle between their outward unit normals at an intersection point
has cosine
\[
 \frac{1+R^2-d_B(R)^2}{2R}=\lambda.
\]
Their contact angle is therefore $a$. The definition as a union also
shows that $E_B(R)$ contains the entire unit ball. For type $C$, the
identity $|\sqrt{1+R^2}\,e_1|^2=1+R^2$ gives orthogonality of the two
circles. These are representatives of the families in
\cite[Proposition 3.22]{CMV}.

\begin{figure}[htbp]
 \centering
 \includegraphics[width=\linewidth]{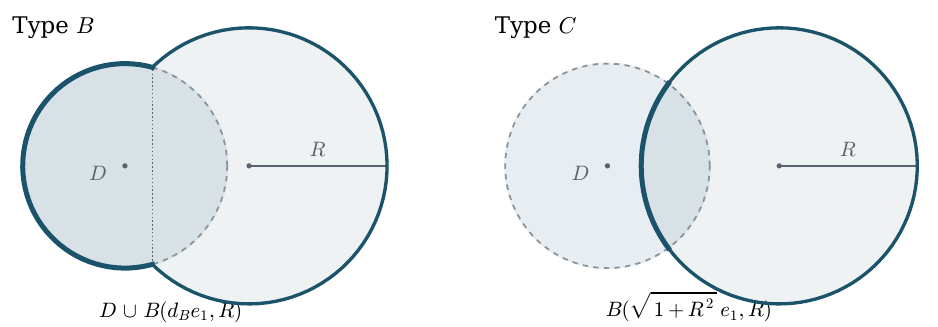}
 \caption{The two candidate families, as described in \eqref{eq:sets},
 drawn at the same radius $R$ with $\lambda=1/2$. The shaded unit ball is
 $D$. Thick boundary portions have weight $\lambda$, and the thinner
 boundary portions have weight $1$.}
 \label{fig:candidates}
\end{figure}

\FloatBarrier
\subsection{Angular and radius parameters}

\begin{figure}[!htbp]
 \centering
 \includegraphics[width=\linewidth]{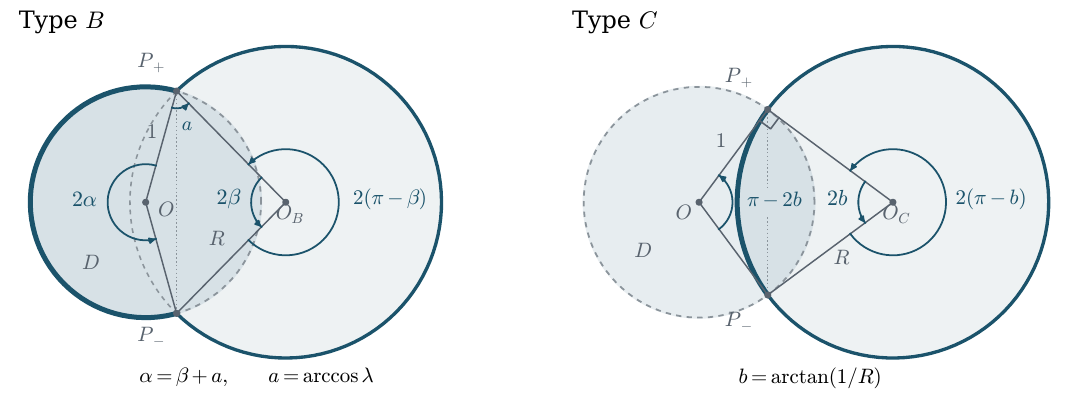}
 \caption{Subtended angles for the two candidate families, with
 $\lambda=1/2$. The centers are $O$, $O_B$, and $O_C$, and the intersection
 points are $P_+$ and $P_-$.}
 \label{fig:subtended-angles}
\end{figure}

For type $B$, let $2\alpha$ be the angle subtended by the exposed
arc of the unit circle, and let $2(\pi-\beta)$ be the angle
subtended by the exterior arc of the radius-$R$ circle.
For type $C$, let $2b$ be the angle subtended by the portion of
its boundary contained in $D$. See Figure~\ref{fig:subtended-angles}
for the labelled angles.

\begin{lemma}\label{lem:charts}
The type-$B$ angular parameter satisfies
\[
 0<\beta\leq\pi-a,\qquad \alpha=\beta+a,\qquad
 R=\frac{\sin\alpha}{\sin\beta}=\lambda+s\cot\beta.
\]
The radius map is a strictly decreasing bijection from $(0,\pi-a]$
onto $[0,\infty)$, with inverse
\begin{equation}\label{eq:beta}
 \beta_\lambda(R)=\frac{\pi}{2}
       -\arctan\frac{R-\lambda}{s}.
\end{equation}
For type $C$, the angular parameter is
\begin{equation}\label{eq:b}
 b(R)=\arctan\frac1R=\frac{\pi}{2}-\arctan R,\qquad R>0,
\end{equation}
and $R=\cot b$ is a strictly decreasing bijection from $(0,\pi/2)$
onto $(0,\infty)$.
\end{lemma}

\begin{proof}
For the triangle given by $OP_+O_B$, the angles at $O$, $P_+$ and $O_B$ are $\pi-\alpha$, $a$ and $\beta$. Since they total $\pi$, this gives $\alpha=\beta+a$. The sine rule gives $\frac{R}{1}=\frac{\sin(\pi-\alpha)}{\sin\beta}$ which leads to $R=\frac{\sin\alpha}{\sin\beta}.$ 
The addition formula for sine then gives
\[
 \frac{\sin(\beta+a)}{\sin\beta}
 =\cos a+\sin a\cot\beta=\lambda+s\cot\beta.
\]
Its derivative with respect to $\beta$ is $-s\csc^2\beta<0$.
At $\beta=\pi-a$ it is zero, and as $\beta\rightarrow0^+$ it tends to
$+\infty$. This proves bijectivity. Formula \eqref{eq:beta} takes
values in $(0,\pi)$, satisfies the required cotangent identity, and
equals $\pi-a$ at $R=0$; it is consequently the inverse on the whole
domain. Formula \eqref{eq:b} and its assertions follow in the same
way from the monotonicity of cotangent on $(0,\pi/2)$.
\end{proof}

The global formula \eqref{eq:beta} is useful when $R<\lambda$, since
then $\beta_\lambda(R)>\pi/2$. When $R>\lambda$ we may also write
\begin{equation}\label{eq:beta-reciprocal}
 \beta_\lambda(R)=\arctan\frac{s}{R-\lambda}.
\end{equation}
We use \eqref{eq:beta-reciprocal} only on this latter domain.
The endpoint $\beta=0$ corresponds to infinite radius and is not a
finite candidate. The endpoint $\beta=\pi-a$ is the unit ball.
Neither endpoint of the type-$C$ angular interval represents a
positive-area finite-radius candidate.

For later calculations, set
\begin{equation}\label{eq:Dlambda}
 D_\lambda(R)=R^2-2\lambda R+1=(R-\lambda)^2+s^2>0.
\end{equation}
Writing $\beta=\beta_\lambda(R)$ and $\alpha=\beta+a$, we obtain
\begin{equation}\label{eq:trig-identities}
 \begin{aligned}
  \sin\beta&=\frac{s}{\sqrt{D_\lambda(R)}},
  &\cos\beta&=\frac{R-\lambda}{\sqrt{D_\lambda(R)}},\\
  \sin\alpha&=\frac{Rs}{\sqrt{D_\lambda(R)}}=R\sin\beta,
  &\cos\alpha&=\frac{\lambda R-1}{\sqrt{D_\lambda(R)}}.
 \end{aligned}
\end{equation}
In particular, the chord joining the two intersection points in the
type-$B$ construction is
$x_1=(1-\lambda R)/d_B(R)=-\cos\alpha$.
The exposed arc of the unit circle has length $2\alpha$, and the
exterior arc has length $2R(\pi-\beta)$.

\subsection{Area and perimeter formulas}

\begin{proposition}\label{prop:formulas}
For $R>0$, the weighted areas and perimeters of \eqref{eq:sets} are
\begin{align}
 \PB(R)&=2\bigl((\pi-\beta_\lambda(R))R
                     +\lambda(\beta_\lambda(R)+a)\bigr),
       \label{eq:PB}\\
 \AB(R)&=R^2\bigl(\pi-S(\beta_\lambda(R))\bigr)
               +S(\beta_\lambda(R)+a)-(1-\lambda)\pi,
       \label{eq:AB}\\
 \PC(R)&=2R\bigl(\pi-(1-\lambda)b(R)\bigr),
       \label{eq:PC}\\
 \AC(R)&=R^2\bigl(\pi-(1-\lambda)S(b(R))\bigr)
               -(1-\lambda)S(\pi/2-b(R)).
       \label{eq:AC}
\end{align}
The type-$B$ formulas extend to $R=0$ with
\begin{equation}\label{eq:B-endpoint}
 \AB(0)=\lambda\pi,\qquad \PB(0)=2\lambda\pi.
\end{equation}
The type-$C$ formulas have continuous extensions
\begin{equation}\label{eq:C-endpoint}
 \AC(0)=0,\qquad \PC(0)=0.
\end{equation}
\end{proposition}

\begin{proof}
For type $B$, the arc lengths computed above give \eqref{eq:PB}.
The chord divides the region into two circular segments. Their
Euclidean areas are
$R^2S(\pi-\beta)=R^2(\pi-S(\beta))$ and $S(\alpha)$.
Since $E_B(R)$ contains $D$, its weighted area is its Euclidean area
minus $(1-\lambda)\pi$. This proves \eqref{eq:AB}.

For type $C$, orthogonality gives an interior arc of length $2Rb$
and an exterior arc of length $2R(\pi-b)$. Weighting these arcs
gives \eqref{eq:PC}. The intersection of the two balls is the union
of circular segments of areas $R^2S(b)$ and $S(\pi/2-b)$.
Subtracting $(1-\lambda)$ times this intersection area from
$\pi R^2$ gives \eqref{eq:AC}. The endpoint identities follow by
substituting $\beta_\lambda(0)=\pi-a$ and using the continuous
extension $b(0)=\pi/2$.
\end{proof}

These formulas agree with the angular formulas in
\cite[pp.~34--35]{CMV} under the changes of variables in
Lemma~\ref{lem:charts}. The value $R=0$ in
\eqref{eq:C-endpoint} is only an analytic extension; $\Cfam$
continues to consist of the positive-radius balls.

\Needspace{7\baselineskip}
\subsection{Monotonicity and the inverse maps}

\begin{lemma}\label{lem:derivatives}
For $R>0$,
\begin{align}
 \PB'(R)&=2\bigl(\pi-S(\beta_\lambda(R))\bigr),
 &\AB'(R)&=R\PB'(R),\label{eq:B-derivatives}\\
 \PC'(R)&=2\bigl(\pi-(1-\lambda)S(b(R))\bigr),
 &\AC'(R)&=R\PC'(R).\label{eq:C-derivatives}
\end{align}
All four maps are strictly increasing on their nonnegative-radius
domains. More precisely,
\begin{equation}\label{eq:derivative-bounds}
 \PB'(R)\geq2S(a)>0,\qquad
 \pi(1+\lambda)<\PC'(R)<2\pi \quad (R>0).
\end{equation}
\end{lemma}

\begin{proof}
Differentiating the angular functions gives
\[
 \beta_\lambda'(R)=-\frac{s}{D_\lambda(R)},
 \qquad b'(R)=-\frac1{1+R^2}.
\]
Thus \eqref{eq:PB} and \eqref{eq:trig-identities} yield
\[
 \frac12\PB'(R)
 =\pi-\beta+(\lambda-R)\beta'
 =\pi-\beta+\sin\beta\cos\beta=\pi-S(\beta).
\]
Differentiating \eqref{eq:AB}, we find
\begin{align*}
 \AB'(R)
 &=2R(\pi-S(\beta))
   +\beta'\bigl(S'(\beta+a)-R^2S'(\beta)\bigr)\\
 &=2R(\pi-S(\beta)).
\end{align*}
The last equality follows from $S'(t)=2\sin^2t$ and
$\sin(\beta+a)=R\sin\beta$.

For type $C$, the identity
$\sin b\cos b=R/(1+R^2)$ gives
\[
 \frac12\PC'(R)
 =\pi-(1-\lambda)b+\frac{(1-\lambda)R}{1+R^2}
 =\pi-(1-\lambda)S(b).
\]
Similarly,
\begin{align*}
 \AC'(R)
 &=2R\bigl(\pi-(1-\lambda)S(b)\bigr)\\
 &\quad +(1-\lambda)b'
       \bigl(S'(\pi/2-b)-R^2S'(b)\bigr)\\
 &=2R\bigl(\pi-(1-\lambda)S(b)\bigr),
\end{align*}
because $\cos b=R\sin b$.

Since $0<\beta\leq\pi-a$, the monotonicity of $S$ implies
$\pi-S(\beta)\geq S(a)>0$. Also $0<S(b)<\pi/2$ for $R>0$.
This proves \eqref{eq:derivative-bounds}. Perimeters therefore
increase strictly, and so do the areas for $R>0$. Continuity at
zero, or integration of the displayed derivatives, includes the
endpoints.
\end{proof}

\begin{proposition}\label{prop:ranges}
The area and perimeter maps are continuous increasing bijections
with ranges
\[
 \begin{array}{ll}
  \AB:[0,\infty)\longrightarrow[\lambda\pi,\infty),
  &\PB:[0,\infty)\longrightarrow[2\lambda\pi,\infty),\\
  \AC:[0,\infty)\longrightarrow[0,\infty),
  &\PC:[0,\infty)\longrightarrow[0,\infty).
 \end{array}
\]
For $R>0$ they satisfy
\begin{align}
 \PB(R)&\geq2\lambda\pi+2S(a)R,
 &\AB(R)&\geq\lambda\pi+S(a)R^2,\label{eq:B-range-bounds}\\
 \pi(1+\lambda)R&<\PC(R)<2\pi R,
 &\frac{\pi(1+\lambda)}2R^2&<\AC(R)<\pi R^2.
 \label{eq:C-range-bounds}
\end{align}
\end{proposition}

\begin{proof}
Integrate \eqref{eq:derivative-bounds} from zero to $R$, using
\eqref{eq:B-endpoint}--\eqref{eq:C-endpoint} and
$A_j'(R)=RP_j'(R)$. The resulting lower bounds imply that all
four maps are unbounded. Continuity and strict monotonicity
give the asserted bijections.
\end{proof}

For $v>\lambda\pi$, let
\begin{equation}\label{eq:area-inverses}
 R_B(v)=\AB^{-1}(v),\qquad R_C(v)=\AC^{-1}(v).
\end{equation}
The C inverse is also defined for every $v>0$.
Lemma~\ref{lem:charts} and Proposition~\ref{prop:ranges} show
that every candidate of a given type and area has this radius,
and hence the same perimeter. In particular, the infima in
\eqref{eq:profiles-def} are attained and
\begin{equation}\label{eq:profiles-radius}
 \IB(v)=\PB(R_B(v)),\qquad \IC(v)=\PC(R_C(v)).
\end{equation}
The profiles $\IB$ and $\IC$ are smooth on $(\lambda\pi,\infty)$
and $(0,\infty)$, respectively. The chain rule gives
\begin{equation}\label{eq:profile-first-derivative}
 \IB'(v)=\frac1{R_B(v)}>0,\qquad
 \IC'(v)=\frac1{R_C(v)}>0.
\end{equation}
We extend $\IB$ continuously to $\lambda\pi$ by
$\IB(\lambda\pi)=2\lambda\pi$.

\section{Comparison at a fixed radius}\label{sec:radius}

The following estimate gives a uniform lower bound for the perimeter difference which is independent of $R$.

\begin{proposition}\label{prop:fixed-radius}
For every $\lambda\in(0,1)$ and $R>0$,
\begin{equation}\label{eq:fixed-radius}
  P_B(R)-P_C(R)>
  2\lambda\bigl(\arccos\lambda-\sqrt{1-\lambda^2}\bigr)>0.
\end{equation}
\end{proposition}

\begin{proof}
Set $a=\arccos\lambda$, $s=\sin a$, and $b=\arctan(1/R)$.
Let $\beta=\beta_\lambda(R)$ and put $X=(R-\lambda)\beta$.
Subtracting \eqref{eq:PC} from \eqref{eq:PB} gives
\[
  \frac{P_B(R)-P_C(R)}{2}
  =\lambda a+(1-\lambda)Rb-X
  =\lambda(a-X)+(1-\lambda)(Rb-X).
\]
We claim that $X<s$ and $X<Rb$. If $R\leq\lambda$, then $X\leq0$
and both inequalities follow. Suppose $R>\lambda$. For $x,y>0$, write
\[
  \Phi(x,y)=x\arctan(y/x)
  =\int_0^y\frac{x^2}{x^2+u^2}\,du.
\]
The integral shows that $\Phi(x,y)<y$ and that $\Phi$ is strictly
increasing in each argument. Since
$\beta=\arctan\bigl(s/(R-\lambda)\bigr)$ in this range, we obtain
\[
  X=\Phi(R-\lambda,s)<s,
  \qquad
  X=\Phi(R-\lambda,s)<\Phi(R,1)=Rb.
\]
It follows that $(P_B(R)-P_C(R))/2>\lambda(a-s)$.
Since $0<a<\pi/2$ and $s=\sin a<a$, the assertion follows.
\end{proof}

\section{Comparison at a fixed perimeter}\label{sec:perimeter}

Set $p_0=2\lambda\pi$. Proposition~\ref{prop:ranges} allows us to
define the unique common-perimeter radii by
\begin{equation}\label{eq:perimeter-inverses}
 r_B(p)=\PB^{-1}(p),\qquad r_C(p)=\PC^{-1}(p),
 \qquad p\geq p_0.
\end{equation}
Here $r_B(p_0)=0$ and $r_C(p_0)>0$. Both inverses are
continuous on $[p_0,\infty)$ and smooth on $(p_0,\infty)$.

\begin{proposition}\label{prop:G}
For $p>p_0$,
\begin{equation}\label{eq:radius-order}
 r_B(p)<r_C(p).
\end{equation}
The common-perimeter area difference
\begin{equation}\label{eq:G}
 G(p)=\AB(r_B(p))-\AC(r_C(p))
\end{equation}
is continuous on $[p_0,\infty)$, smooth on $(p_0,\infty)$,
and satisfies
\begin{equation}\label{eq:G-derivative}
 G'(p)=r_B(p)-r_C(p)<0.
\end{equation}
\end{proposition}

\begin{proof}
Since $r_B(p)>0$, Proposition~\ref{prop:fixed-radius} gives
\[
 \PC(r_B(p))<\PB(r_B(p))=p=\PC(r_C(p)).
\]
Strict monotonicity of $\PC$ proves \eqref{eq:radius-order}.
The inverse function theorem applies because $\PB'$ and $\PC'$
are positive. For $j=B,C$, the chain rule and
\eqref{eq:B-derivatives}--\eqref{eq:C-derivatives} give
\[
 \frac{d}{dp}A_j(r_j(p))
 =\frac{A_j'(r_j(p))}{P_j'(r_j(p))}=r_j(p).
\]
Subtracting the two identities proves
\eqref{eq:G-derivative}. The endpoint continuity follows
from continuity of the maps and their inverses.
\end{proof}

We record how the sign of $G$ compares the profiles at a
common area.

\begin{lemma}\label{lem:sign}
For $v>\lambda\pi$ and $p=\IB(v)$,
\begin{equation}\label{eq:sign-relation}
 \sgn G(p)=\sgn\bigl(\IC(v)-\IB(v)\bigr).
\end{equation}
\end{lemma}

\begin{proof}
By definition, $\AB(r_B(p))=v$, so
$G(p)=v-\AC(r_C(p))$. Since both $\AC$ and $\PC$ increase
strictly,
\[
 v>\AC(r_C(p))
 \quad\Longleftrightarrow\quad
 R_C(v)>r_C(p)
 \quad\Longleftrightarrow\quad
 \IC(v)>p.
\]
The same argument gives equivalence in the equality case
and in the reversed-inequality case.
\end{proof}

\section{Existence and uniqueness of the transition}\label{sec:existence}

We first compare the type-$C$ balls with balls contained in the unit ball.
The same estimate will give the sign of $G$ at the lower endpoint.

\begin{lemma}\label{lem:small-area}
For every $R>0$,
\[
 \PC(R)^2>4\pi\lambda\,\AC(R).
\]
Consequently, $\IC(v)>2\sqrt{\pi\lambda v}$ for every $v>0$.
\end{lemma}

\begin{proof}
By \eqref{eq:C-range-bounds},
\[
 \frac{\PC(R)^2}{\AC(R)}
 >\frac{\pi^2(1+\lambda)^2R^2}{\pi R^2}
 =\pi(1+\lambda)^2
 >4\pi\lambda.
\]
The last inequality is equivalent to $(1-\lambda)^2>0$.
Putting $R=R_C(v)$ proves the second assertion.
\end{proof}

\begin{proof}[Proof of Theorem~\ref{thm:transition}]
Fix $\lambda\in(0,1)$ and retain the notation
$a=\arccos\lambda$, $s=\sin a$, and $p_0=2\lambda\pi$.
We first prove $G(p_0)>0$. Set $\rho=r_C(p_0)$. By
Lemma~\ref{lem:small-area},
\[
 \AC(\rho)
 <\frac{\PC(\rho)^2}{4\pi\lambda}
 =\frac{(2\lambda\pi)^2}{4\pi\lambda}
 =\lambda\pi.
\]
Since $r_B(p_0)=0$ and $\AB(0)=\lambda\pi$, it follows that
\[
 G(p_0)=\lambda\pi-\AC(\rho)>0.
\]

For $p>p_0$, abbreviate $r_j=r_j(p)$, $j=B,C$, using
\eqref{eq:perimeter-inverses}. Proposition~\ref{prop:G} gives
$r_B<r_C$. Since $\PC'<2\pi$ by \eqref{eq:derivative-bounds},
the estimate \eqref{eq:fixed-radius} implies
\[
 2\pi(r_C-r_B)
 >\PC(r_C)-\PC(r_B)
 =\PB(r_B)-\PC(r_B)
 >2\lambda(a-s).
\]
Thus \eqref{eq:G-derivative} gives
\[
 G'(p)=r_B-r_C<-\frac{\lambda(a-s)}{\pi}.
\]
Integrating and using continuity at $p_0$, we find
\[
 G(p)\leq G(p_0)-\frac{\lambda(a-s)}{\pi}(p-p_0).
\]
In particular, $G(p)\to-\infty$ as $p\to\infty$. Since $G(p_0)>0$,
continuity and strict monotonicity give a unique $p_*>p_0$ with
$G(p_*)=0$. Define
\begin{equation}\label{eq:vstar}
 v_*=\AB(r_B(p_*))=\AC(r_C(p_*)).
\end{equation}
Since $r_B(p_*)>0$, strict monotonicity of $\AB$ implies
$v_*>\lambda\pi$. The two candidates in \eqref{eq:vstar} have
perimeter $p_*$, so $\IB(v_*)=\IC(v_*)=p_*$.

For any $v>\lambda\pi$, the strict increase of $\IB$ gives
\[
 v<v_*\ \Longleftrightarrow\ \IB(v)<p_*,
 \qquad
 v>v_*\ \Longleftrightarrow\ \IB(v)>p_*.
\]
Since $G$ is positive before $p_*$ and negative after $p_*$,
Lemma~\ref{lem:sign} proves \eqref{eq:transition-signs}.
It also proves uniqueness of the common-area intersection.

It remains to prove transversality and smooth dependence on $\lambda$.
We now display the dependence of the profiles on $\lambda$.
The formulas for $a$, $s$, $\beta_\lambda(R)$, and the areas and
perimeters are jointly smooth in $(\lambda,R)$ for
$\lambda\in(0,1)$ and $R>0$. The derivatives
$\partial_R A_j=R\partial_RP_j$ are strictly positive.
The implicit function theorem therefore gives a smooth area inverse
near every point in its domain. Uniqueness of each inverse implies that
these local functions agree where their domains overlap. Thus
$R_B(\lambda,v)$ and $R_C(\lambda,v)$, and hence the profiles
$\IB(\lambda,v)$ and $\IC(\lambda,v)$, are smooth on
\[
 \mathcal U=\{(\lambda,v):\lambda\in(0,1),\ v>\lambda\pi\}.
\]

At the crossing, both candidates have perimeter $p_*$. By
Proposition~\ref{prop:G},
\[
 R_B(v_*)=r_B(p_*)<r_C(p_*)=R_C(v_*).
\]
Combining this with \eqref{eq:profile-first-derivative} gives
\begin{equation}\label{eq:transverse}
 \partial_v(\IB-\IC)(\lambda,v_*(\lambda))
 =\frac1{R_B(v_*)}-\frac1{R_C(v_*)}>0.
\end{equation}
Apply the implicit function theorem to
$\IB(\lambda,v)-\IC(\lambda,v)=0$ at any
$(\lambda,v_*(\lambda))$. By \eqref{eq:transverse}, this equation
has a smooth local solution for $v$ as a function of $\lambda$.
The uniqueness of the crossing proved above makes all such local
solutions agree. Hence $v_*$ is smooth on $(0,1)$, and so is
$p_*(\lambda)=\IB(\lambda,v_*(\lambda))$.
\end{proof}

\begin{proof}[Proof of Corollary~\ref{cor:persistence}]
By Theorem~\ref{thm:transition}, the inequality
$\IC(v_0)\leq\IB(v_0)$ implies $v_0\geq v_*$. Hence $v>v_0$
implies $v>v_*$, and therefore $\IC(v)<\IB(v)$.
\end{proof}

\section{The isoperimetric sets}\label{sec:consequences}

\begin{proof}[Proof of Corollary~\ref{cor:geometry}]
We will use the existence and the exhaustive candidate
classification in \cite[Theorem 3.18 and Proposition 3.22]{CMV}.
For $0<v\leq\lambda\pi$, a ball contained in $D$ of radius
$\sqrt{v/(\lambda\pi)}$ has perimeter
$2\sqrt{\pi\lambda v}$. Lemma~\ref{lem:small-area}
shows that every type-$C$ ball of the same area has strictly
larger perimeter. A type-$B$ region has area at least
$\lambda\pi$, with equality only at $R=0$. Therefore
the minimizers below $\lambda\pi$ are precisely the
interior balls. At $v=\lambda\pi$, a unit ball
contained in $D$ must equal $D$.

For $v>\lambda\pi$, type $A$ is not isoperimetric. Since a
minimizer exists and must have type $B$ or type $C$,
\begin{equation}\label{eq:full-profile}
 \mathcal I_\lambda(v)=\min\{\IB(v),\IC(v)\}.
\end{equation}
Theorem~\ref{thm:transition} now gives the asserted types
on either side of $v_*$, and both types at $v_*$. Finally,
the area-radius bijections in Proposition~\ref{prop:ranges}
give uniqueness within each family up to rotations.
\end{proof}


\begin{thebibliography}{LPPS}

\bibitem[CMV]{CMV}
A. Ca\~nete, M. Miranda Jr., and D. Vittone,
\emph{Some isoperimetric problems in planes with density},
J. Geom. Anal. \textbf{20} (2010), 243--290.
\href{https://doi.org/10.1007/s12220-009-9109-4}{doi:10.1007/s12220-009-9109-4}.
Preprint: \href{https://arxiv.org/abs/0906.1256}{arXiv:0906.1256v1}.
Section, proposition, theorem, and page locators used here refer to this
arXiv version.

\bibitem[LPPS]{LPPS}
S. Leon, R. Pavlak, E. Pulla, X. S. Shen, \emph{A comparison theorem for the planar strip isoperimetric problem} (2026), \href{https://arxiv.org/abs/2609.36564}{arXiv:2609.36564}.


\end{thebibliography}
\end{document}